\documentclass[11pt,reqno,oneside]{amsart}
\usepackage[a4paper,textwidth=153mm,textheight=230mm,centering,headsep=6mm]{geometry}
\usepackage{amsmath,amssymb,booktabs,tikz}
\usepackage[expansion=false]{microtype}
\usepackage[hidelinks]{hyperref}
\hypersetup{pdftitle={Steinhaus's minimax problem in normed planes}}
\newtheorem{theorem}{Theorem}[section]
\newtheorem{lemma}[theorem]{Lemma}

\newtheorem{corollary}[theorem]{Corollary}

\newcommand{\RR}{\mathbb R}

\newcommand{\area}[1]{\lvert #1\rvert}
\newcommand{\per}{\operatorname{per}}
\newcommand{\diam}{\operatorname{diam}}

\numberwithin{equation}{section}
\title{Steinhaus's minimax problem in normed planes}
\author[S. Wang]{Shanshan Wang}
\address{Bolyai Institute, University of Szeged, Aradi v\'ertan\'uk tere 1,
H-6720 Szeged, Hungary, and Department of Basic Sciences, GAMF Faculty
of Engineering and Computer Science, John von Neumann University,
Izs\'aki \'ut 10, 6000 Kecskem\'et, Hungary}
\email{shanshanwang@server.math.u-szeged.hu}
\thanks{Partially supported by the Hungarian Science Foundation (NKFIH) grants 147544, and 2024-1.2.8-TÉT-IPARI-CN-2025-00011, and by the University Research Scholarship Programme (EKÖP) no. EKÖP-26-3-SZTE-475.}
\date{}

\begin{document}
\begin{abstract}
We determine the sharp supremal isoperimetric-ratio bound for
plane tilings in the presence and in the absence of convexity.
For locally finite convex tilings of a normed plane with
isoperimetrix \(W\), the minimum is \(4A_6(W)\), where \(A_6(W)\)
is the least area of a polygon with at most six sides enclosing
\(W\). Neither an upper nor a lower diameter bound is required,
and the bound is forced outside every bounded region. In the
Euclidean plane, equality forces the regular hexagonal tiling.
For bounded Jordan tiles with a common lower diameter bound,
the infimum is \(4|W|\), even if the tiles are required to be simple
polygons. Attainment is equivalent to \(W\) being a parallelogram
or a centrally symmetric hexagon. In particular, the two Euclidean
values are \(8\sqrt3\) and \(4\pi\), with the latter unattained.
We also give a periodic polygonal counterexample to hexagonal
optimality with just two translation orbits, the minimum possible.
\end{abstract}
\maketitle

\section{Introduction and preliminaries}
A tiling in this paper covers the plane by compact sets with
nonempty, pairwise disjoint interiors. Local finiteness, when
assumed, means that each compact set meets finitely many tiles.
For a tile \(F\) of positive area we write
\[
 I_M(F)=\frac{P_M(F)^2}{|F|},\qquad
 I(F)=\frac{\per(F)^2}{|F|},
\]
where \(P_M\) denotes normed perimeter and \(\per\) Euclidean
perimeter. For Jordan tiles we assume that the boundary is
rectifiable and take its length in the indicated metric.

The congruent unit-area question of Steinhaus is covered by the
Euclidean honeycomb theorem \cite{Hales}. A broader question
in \cite[Problem~C15]{CFG} asks whether regular hexagons minimize
\(\sup_F I(F)\) among tilings with a common positive lower bound
on diameters, without an equal-area or convexity requirement.
L\'angi and Wang \cite[Section~5]{LW} proved a mean-ratio
inequality for normal convex tilings. Davis \cite{Davis} obtained
the sharp Euclidean convex minimax value when diameters are bounded
below, without assuming an upper bound. His disk-window argument,
together with \cite[Remark~5.1]{LW}, also gives the normed minimax
bound under a common lower diameter bound: a finite supremum of the
isoperimetric ratios and the diameter bound give the required
inradius and aspect-ratio control. Earlier examples of Fejes T\'oth \cite{FTcorr} concern
a ratio of sums instead of the supremum of tilewise ratios.

In Section~\ref{sec:steinhaus} we remove both diameter bounds
for locally finite convex tilings and prove the Euclidean equality
classification. The same method shows that the sharp bound is
forced outside every prescribed disk. The case of convex tilings
with compact accumulation and without a common lower size bound is
not covered. In Section~\ref{sec:nonconvex} we determine the exact
infimum in the C15 setting for bounded rectifiable Jordan tiles. A family of expanding
polygonal tiles shows that simple polygons already suffice for
this infimum. Our separate periodic construction uses two
translation orbits and does not determine the sharp periodic
infimum. Neither result requires the tiles to have equal areas.

Fix a Euclidean structure and its area measure on \(\RR^2\), and
write \(D\) for the Euclidean unit disk. Let \(M=-M\) be the unit
ball of the norm and \(W=-W\) its isoperimetrix, obtained by
rotating the polar of \(M\) through \(\pi/2\). For a convex body
\(K\), let \(h_K(u)=\max_{x\in K}\langle x,u\rangle\).
Write \(V(F,K)\) for mixed area, normalized by
\(\area{F+tK}=\area F+2tV(F,K)+t^2\area K\). For a polygon \(F\)
with sides \(e\) of Euclidean length \(|e|\) and outer unit normal
\(u_e\), the support-function formula gives
\begin{equation}\label{eq:mixedper}
 \mathcal P_K(F):=2V(F,K)=\sum_e |e|h_K(u_e),\qquad
 P_M(F)=\mathcal P_W(F),\qquad \per(F)=\mathcal P_D(F).
\end{equation}
Here \(P_M\) denotes normed perimeter and \(\per\) Euclidean
perimeter. Minkowski's first inequality gives
\(\mathcal P_K(F)\ge2\sqrt{\area F\area K}\), with equality for
full-dimensional convex bodies exactly when they are homothetic.

Let \(A_k=A_k(W)\) be the least area of a polygon with at most \(k\)
sides containing \(W\), and put \(u_k=2\sqrt{A_k}\).
For a unit-area convex \(k\)-gon \(F\) let \(F^*\) be the intersection
of the supporting half-planes of \(W\) with the outer normals of \(F\).
Then \(\mathcal P_W(F)=\mathcal P_{F^*}(F)\) and
\begin{equation}\label{eq:cell}
                     P_M(F)\ge 2\sqrt{\area{F^*}}\ge u_k .
\end{equation}
This is Chakerian's polygonal isoperimetric inequality
\cite{Chakerian,LW}. Dowker's theorem gives the discrete convexity
of \(A_k\) and a centrally symmetric minimizer at \(k=6\)
\cite{Dowker,LW}. Its genuine sides support \(W\), so
\eqref{eq:mixedper} gives perimeter twice its area. After rescaling,
its translates tile with the least perimeter of a unit-area
centrally symmetric hexagonal tile,
\begin{equation}\label{eq:hex}
                         h(W)=2\sqrt{A_6(W)} .
\end{equation}
Parallelograms are included as degenerate centrally symmetric hexagons.

\section{Convex tilings without diameter bounds}\label{sec:steinhaus}
\subsection{Angle transport without size bounds}\label{sec:angflow}
In this subsection the tiles are compact convex sets with nonempty
interiors and no common size bounds. Local finiteness means that
every compact set meets only finitely many tiles.
In a locally finite convex tiling, every boundary point belongs
to another tile: approach the point from outside the tile and
use local finiteness. Two distinct tiles meet in a point or
a line segment if they meet at all, by convex separation.
Only finitely many tiles meet a given tile. Its boundary is
therefore covered by finitely many segments and points, and
the tile is a polygon. Subdivide each side at every corner of
another tile on that side. At a resulting tiling vertex \(v\),
incident tiles fill all sectors around $v$; there are at least
three, since any two convex sectors that fill the circle would
both be flat and $v$ would not be a corner. Write $k(F)$ for
the resulting edge count and $d(v)$ for the number of sectors.

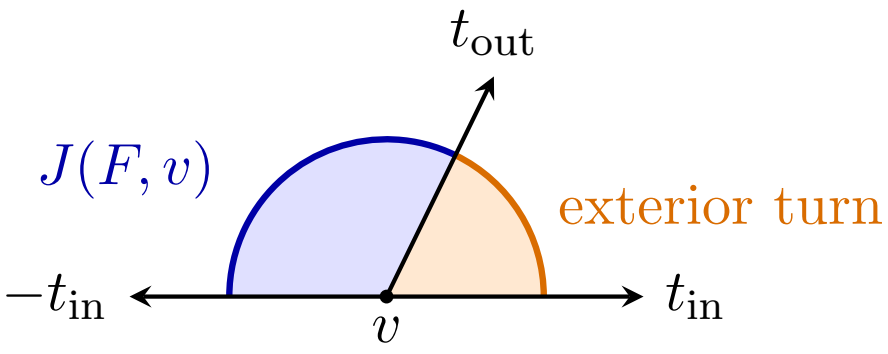
\begin{figure}[htbp]
\centering
\begin{tikzpicture}[x=1cm,y=1cm,>=stealth]
 \fill[blue!12] (0,0)--(64:1.04) arc[start angle=64,end angle=180,radius=1.04]--cycle;
 \fill[orange!18] (0,0)--(0:1.04) arc[start angle=0,end angle=64,radius=1.04]--cycle;
 \draw[blue!65!black,very thick] (64:1.04) arc[start angle=64,end angle=180,radius=1.04];
 \draw[orange!85!black,very thick] (0:1.04) arc[start angle=0,end angle=64,radius=1.04];
 \draw[thick,->] (0,0)--(64:1.62) node[above] {\(t_{\rm out}\)};
 \draw[thick,->] (0,0)--(1.7,0) node[right] {\(t_{\rm in}\)};
 \draw[thick,->] (0,0)--(-1.7,0) node[left] {\(-t_{\rm in}\)};
 \fill (0,0) circle (1.3pt) node[below] {\(v\)};
 \node[blue!65!black,anchor=east] at (-1.0,0.84) {\(J(F,v)\)};
 \node[orange!85!black,anchor=west] at (1.0,0.61) {exterior turn};
\end{tikzpicture}
\caption{Directions at a convex corner, drawn with their common origin
at \(v\). The incoming direction points forward, not back along the
old side. The two colored arcs form one semicircle.}
\label{fig:angle-transport}
\end{figure}

Choose an atomless, antipodally invariant nonnegative measure
$\lambda$ on the circle of directions with total mass $6$.
Every semicircle has mass $3$. At a vertex $v$ of $F$, let
$J(F,v)$ be the interior sector of directions, including the
semicircle at a flat subdivision, and put
\[
 a(F,v)=\lambda(J(F,v))-2 .
\]
Then \(\sum_{F\ni v}a(F,v)=6-2d(v)\le0\).
For a tile oriented counterclockwise, the arc of its exterior
turn at $v$ joins the incoming and outgoing tangent directions.
Let \(t_{\rm in}\) be the direction of travel into \(v\) and
\(t_{\rm out}\) the direction of travel away from it. On the direction
circle, the counterclockwise arc from \(t_{\rm in}\) to \(t_{\rm out}\)
is the exterior turn; the next arc, from \(t_{\rm out}\) to
\(-t_{\rm in}\), is \(J(F,v)\) (Figure~\ref{fig:angle-transport}).
Together they make one semicircle, since its endpoints are antipodal.
Writing \(\theta(F,v)\) for the \(\lambda\)-mass of the exterior turn, we
therefore have \(\lambda(J(F,v))+\theta(F,v)=3\), with no mass counted
twice at the common endpoint. Thus \(a(F,v)=1-\theta(F,v)\).
As the boundary is traversed, the exterior turns partition the circle
of directions up to endpoints, with an empty turn at a flat incidence.
Consequently
\begin{equation}\label{eq:charges}
 \sum_{v\in F}a(F,v)=k(F)-6,\qquad
 \sum_{v\in F}(-a(F,v))_+\le \sum_{v\in F}\theta(F,v)=6 .
\end{equation}
With $\lambda$ proportional to angle these are the usual Euclidean
angle charges.

\begin{lemma}[Exclusion of defects]\label{lem:flow}
Assume that $|F|\ge c(\diam F)^2$ for all tiles with a common
$c>0$. Suppose every tile either has $k(F)\ge7$ or has all
incidence charges zero. Then no tile has $k(F)\ge7$.
\end{lemma}
\begin{proof}
At every vertex send the entire positive charge to negative
incidences, never exceeding their absolute negative charges.
The inequality at the vertex guarantees that this can be done.
Only tiles with $k(F)\ge7$ participate. For such a tile write
$O(F)$ and $I(F)$ for its total outflow and inflow, and $t(F,G)$
for the total sent from $F$ to $G$. By \eqref{eq:charges},
\[
 O(F)-I(F)\ge k(F)-6\ge1,\qquad I(F)\le6.
\]
It follows that $I(F)\le \rho O(F)$ for $\rho=6/7$.

If there is a participating tile $F_0$, start a probability
distribution there and take steps from $F$ to $G$ with
probability $t(F,G)/O(F)$. Denote the law after $j$ steps by $\mu_j$.
Because $O(F_0)\ge1$, the initial law satisfies $\mu_0(F)\le O(F)$.
Inductively,
\[
 \mu_{j+1}(G)=\sum_F \mu_j(F)\frac{t(F,G)}{O(F)}
    \le\rho^j I(G)\le \min\{\rho^{j+1}O(G),6\rho^j\}.
\]
Thus $\|\mu_{j+1}\|_2^2\le6\rho^j$, since $\|\mu_{j+1}\|_1=1$.
The sum of their $\ell^2$ norms is finite, and the total
occupation weight \(m(F)=\sum_{j\ge0}\mu_j(F)\) belongs to $\ell^2$.

Let $B_R$ be the closed Euclidean disk of radius $R$ about the
origin. Set $w_R(F)=\min\{1,\diam F/R\}$ when $F$ meets the
annulus $R\le |x|\le2R$, and set $w_R(F)=0$ otherwise.
For each nonzero term choose a point of $F$ in this annulus
and contract $F$ about that point by the factor
$\min\{1,R/\diam F\}$. The copy stays in $F$, lies in $B_{3R}$,
and has area at least $cR^2 w_R(F)^2$. The disjoint interiors give
\[
 \sum_F w_R(F)^2\le9\pi/c .
\]
Each fixed tile is bounded, so its weight tends to zero as
$R\to\infty$. Approximation of $m$ by finitely supported vectors
and Cauchy--Schwarz give $\sum_F m(F)w_R(F)\to0$.

Take $R$ large enough that $F_0\subset B_R$. Consecutive tiles
on a path meet, since transfers occur at shared vertices.
If its last tile is disjoint from $B_{2R}$, the union of the
path tiles is connected and its radial projection covers
$[R,2R]$. The part contributed within this interval by any tile
has length at most $Rw_R(F)$. The sum of the weights along
the path, with repeated visits counted, is thus at least one.
For fixed $R$, local finiteness and $\|\mu_j\|_\infty\to0$
show that the chance of ending in a tile that meets $B_{2R}$
tends to zero. Taking the expectation and letting $j\to\infty$
gives $\sum_F m(F)w_R(F)\ge1$. Letting $R\to\infty$ contradicts the
vanishing of this pairing.
\end{proof}

\noindent In particular, if every tile of a locally finite convex
tiling has at least seven genuine sides, then
$\inf_F |F|/(\diam F)^2=0$. No restrictions on vertex degree
or on the number of neighboring tiles are needed beyond local finiteness.

\begin{corollary}[The convex bound beyond every bounded region]
\label{cor:tail}
In every locally finite convex planar tiling with
\(|F|\ge c(\diam F)^2\) for a fixed \(c>0\), infinitely many tiles
have at most six graph edges. Consequently, in every normed plane
and for every locally finite convex tiling there are tiles lying
outside any prescribed disk with \(I_M(F)\ge4A_6(W)\).
The sharp minimax value is unchanged if one takes the supremum
only over tiles disjoint from a prescribed disk.
\end{corollary}
\begin{proof}
Allow a finite exceptional set \(S\) in Lemma~\ref{lem:flow}.
Write \(D\) for the tiles outside \(S\) with \(k(F)\ge7\), and assume
all other tiles outside \(S\) have zero incidence charges. First route
charges on the full tiling as in the lemma. Let \(O(F)\) and \(I(F)\)
be the total outflow and inflow in that routing, including transfers to
and from \(S\), and set \(\rho=6/7\). Start a finite-support mass
\(\nu\) on \(D\), with \(0\le \nu(F)\le O(F)-I(F)\). A path at \(F\in D\)
uses the original probabilities \(t(F,G)/O(F)\), but stops upon entry
to \(S\). Write \(P\) for the resulting substochastic kernel on \(D\).
For \(G\in D\) we have \((OP)(G)=\sum_{F\in D}t(F,G)\le I(G)\), where
\(O\) on the left is restricted to \(D\). Thus the partial occupation
mass \(m_N=\sum_{j=0}^N \nu P^j\) satisfies
\(m_{N+1}=\nu+m_NP\le\nu+I\le O\) by induction.
The cumulative mass absorbed at \(G\in S\) is at most
\(\sum_{F\in D}O(F)t(F,G)/O(F)\le I(G)\).
The original incoming capacity gives \(\sum_{G\in S}I(G)\le6|S|\).
As in Lemma~\ref{lem:flow}, \(\|\nu P^{j+1}\|_\infty\le6\rho^j\)
and \(\|\nu P^{j+1}\|_1\le\|\nu\|_1\), so the total occupation
mass \(m\) lies in \(\ell^2\).
If the initial mass exceeds \(6|S|\), a fixed positive mass survives
at every time. For a fixed sufficiently large annulus, local
finiteness and the sup-norm decay force that mass to cross the
annulus. Consequently the pairing \(\sum_F m(F)w_R(F)\) is bounded
below by a positive constant for all large \(R\), contradicting its
convergence to zero. If there are only finitely many tiles with at
most six edges, choose these as \(S\) and start mass \(1\) on more
than \(6|S|\) other tiles.

For the consequence, a finite uniform bound on the ratios gives
uniform fatness as in Theorem~\ref{thm:steinhaus-convex}. Apply
polygonal isoperimetry on the infinitely many low-edge tiles.
If the ratios are unbounded, discarding the finitely many tiles
meeting a given disk leaves them unbounded. The translative
hexagonal optimizer attains the claimed tail value. Niven
\cite[Corollaries 2--3]{Niven} proves the infinite-tile conclusion
under area and perimeter bounds. Davis \cite{Davis} proves it under
a uniform lower bound on inradius and a uniform aspect-ratio bound,
with a stronger disk-window average statement in that setting.
Here compact accumulation is still excluded.
\end{proof}

\subsection{Sharp value and rigidity}
\begin{theorem}\label{thm:steinhaus-convex}
In a normed plane with isoperimetrix \(W\), the minimum of
\(\sup_{F\in\mathcal S} I_M(F)\) among locally finite convex tilings
is \(4A_6(W)\). Neither a common upper nor a common lower bound
on tile sizes is needed.
\end{theorem}
\begin{proof}
Suppose \(\sup I_M<4A_6(W)\). By scaling \eqref{eq:cell} to
arbitrary area, a tile with at most six genuine sides has
\(I_M(F)\ge4A_6(W)\); thus every tile has at least seven genuine
sides. Norm equivalence gives \(P_M(F)\ge b\per(F)\ge 2b\diam F\)
for a common \(b>0\). A finite uniform ratio bound \(J\) gives
\[
 |F|\ge (4b^2/J)(\diam F)^2 .
\]
Lemma~\ref{lem:flow} excludes a locally finite tiling with these
properties. The translative tiling by a centrally symmetric
minimizer of \(A_6(W)\) attains \(4A_6(W)\), by \eqref{eq:hex}.
\end{proof}

\begin{corollary}[Euclidean rigidity]\label{thm:convex-rigidity}
In Euclidean space the sharp value is \(8\sqrt3\). A locally
finite convex tiling attains it precisely when it is a
regular hexagonal tiling, up to similarity.
\end{corollary}
\begin{proof}
For the Euclidean unit disk \(D\),
\(A_k(D)=k\tan(\pi/k)\) is strictly decreasing for \(k\ge3\);
in particular \(4A_6(D)=8\sqrt3\).
At that bound every tile has at least six genuine sides.
A tile with \(k(F)=6\) must, by equality in \eqref{eq:cell},
be an \emph{unsubdivided} regular hexagon.
For \(\lambda\) proportional to angle its charges all vanish.
A regular hexagon with a flat subdivision would instead have
a charge of one at that incidence and would be a defect.
Lemma~\ref{lem:flow} rules out all defects. Each side is now
shared in full: any proper positive-length contact would
subdivide the side of at least one of the tiles.
The regular hexagon across a whole side is unique. The
side-adjacency graph is connected, since a generic segment
between tile interiors can avoid the finitely many vertices
in a fixed bounded neighborhood of the segment. Propagating
across sides gives the regular hexagonal tiling.
\end{proof}

\begin{corollary}[Rigidity in a calibrated norm]\label{cor:cal}
Assume that $A_5(W)>A_6(W)$ and that all minimizing circumscribed
hexagons for $W$ have the same normal directions. Every locally
finite minimax tiling is then a translate and dilation of the
translative tiling by a centrally symmetric minimizing hexagon.
\end{corollary}
\begin{proof}
There is a centrally symmetric minimizer $H$. Its six tangent
directions form three antipodal pairs. Choose an atomless
antipodal $\lambda$ assigning mass one to each of the six
arcs between consecutive tangent directions, for example by
taking constant density on each arc. Equality in the normed
minimax bound excludes tiles with at most five genuine sides.
A tile with $k(F)=6$ is positively homothetic to a minimizing
hexagon by \eqref{eq:cell}, hence its turns span the six
prescribed arcs and its charges vanish. Lemma~\ref{lem:flow}
forces $k(F)=6$ for every tile. Fixed normal directions
determine a unique tangential polygon circumscribed about $W$,
so every tile is positively homothetic to $H$. On a shared
whole side the corresponding sides of $H$ have opposite
normals and equal lengths, by central symmetry. Neighboring
tiles thus have the same scale, and the positive translate
across a prescribed side is unique. Propagating across the
connected side-adjacency graph yields the claimed tiling.
\end{proof}

\begin{corollary}[A positive lower bound on areas]\label{cor:equal-minimax}
Suppose the areas of all tiles have a common positive lower bound.
For convex tilings in this class the same minimax value holds,
and in the Euclidean case the equality classification is unchanged,
without
requiring local finiteness in the definition of the tiling.
In particular, this covers every convex unit-area tiling.
\end{corollary}
\begin{proof}
A finite uniform ratio bound gives $|F|\ge c(\diam F)^2$ as before.
The positive area lower bound gives $\diam F\ge d_0>0$ (for
example $F$ is contained in the disk of radius $\diam F$ about
any of its points). For any compact set $K$, contract each tile
that meets $K$ about a point in the intersection until its
diameter is $d_0$. These copies have disjoint interiors, each
has area at least $cd_0^2$, and all lie within distance $d_0$
of $K$. Only finitely many can occur, proving local finiteness.
An infinite supremum of the ratios satisfies the lower bound
trivially and cannot attain equality.
\end{proof}

Theorem~\ref{thm:steinhaus-convex} concerns the supremum of
individual ratios, not their average. With a positive lower bound
on diameters, the disk-window argument of Davis still gives the
separate lower bound on the \(\limsup\) of disk-window arithmetic
means in Appendix~\ref{app:window}. It gives no corresponding bound
on their \(\liminf\).

\paragraph{Compact accumulation.}
Uniform control of the ratios alone does not establish local
finiteness under the convention of closed tiles with disjoint
interiors covering the plane. Tile \(y\le0\) and \(y\ge1\) by unit
squares and tile each band \(2^{-j-1}\le y\le2^{-j}\), \(j\ge0\), by
squares of side \(2^{-j-1}\). The accumulation line is covered by
the lower unit squares. This example has constant ratio \(16\),
so it illustrates the hypothesis and does not disprove the
Euclidean value \(8\sqrt3\). Our argument does not decide the
unequal-area Euclidean problem when compact accumulation is allowed.
If \(W\) is a parallelogram or a centrally symmetric hexagon, the
unrestricted normed value is \(4|W|\): the anisotropic isoperimetric
inequality already gives that bound and translates of \(W\) attain it.

\section{Tilings without convexity}\label{sec:nonconvex}
\subsection{The exact infimum for rectifiable Jordan tiles}
\begin{lemma}\label{lem:twocross}
Two strictly convex positive homothets whose interiors overlap, but
neither of which contains the other, have exactly two common boundary
points.
\end{lemma}
\begin{proof}
Put the center of the homothety at
zero. It is exterior to both sets, since otherwise the smaller
would lie in the larger. On each ray meeting the smaller disk,
its radial interval is \([a,b]\), \(a>0\); the larger disk has
interval \([Ba,Bb]\) (where \(B>1\) is the homothety ratio).
A common boundary point occurs exactly when \(b=Ba\).
The convex intersection is contained in an open half-plane from
the homothety center, and the rays meeting it form a closed
angular interval of positive length. Every interior ray of this
interval meets the interior of the intersection, so \(b>Ba\)
there. Each of the two extreme rays is supporting and meets it
at one point by strict convexity, so \(b=Ba\) there. Thus exactly
two crossings occur, and the radial intervals enter or leave
overlap at these crossings.
\end{proof}

\begin{theorem}\label{thm:jordan}
Fix \(d_0>0\). In a normed plane with isoperimetrix \(W\), the
infimum of \(\sup_F I_M(F)\) among tilings by bounded rectifiable
Jordan tiles of diameter at least \(d_0\) is \(4|W|\). It is
attained precisely for norms whose isoperimetrix is a parallelogram
or a centrally symmetric hexagon. In particular the Euclidean
infimum is \(4\pi\) and is not attained. Allowing holes does not
lower the infimum when the perimeter is total rectifiable boundary length (or anisotropic finite perimeter for the lower bound).
\end{theorem}
\begin{proof}
First, if \(F\) is a Jordan disk, then
\(P_M(F)\ge P_M(\operatorname{conv}F)\).
For example, Cauchy's projection formula and central symmetry
write the norm of a vector \(v\) as
\(\frac14\int_{\partial W}|\langle v,n_W\rangle|\,ds\),
where \(n_W\) is the Euclidean unit outer normal defined almost
everywhere. In this formula the width of \(W\) in the direction
perpendicular to \(v\) is twice the relevant support value.
The total variation of the projection of \(\partial F\) on
any line is at least twice its width, with equality for the
boundary of a convex body. Integrating gives the asserted
perimeter comparison. Since \(|F|\le|\operatorname{conv}F|\),
Minkowski's first inequality gives \(I_M(F)\ge4|W|\).
Equality forces \(F=\operatorname{conv}F\) (a proper closed
subset of its full-dimensional hull would lose positive area),
and then \(F\) is homothetic to \(W\).
For a tile with holes the same lower bound follows from the
anisotropic isoperimetric inequality \cite{FMP}, or by filling its holes
when it has an outer Jordan boundary; the argument below needs no holes.

For the upper bound we give the construction first for any
centrally symmetric strictly convex disk \(K\) and a vector
\(u\in\partial K\). Choose \(B>3\), put \(R_n=B^n\) for \(n\ge-1\),
and let
\[
  D_n=(-1)^n(R_n-R_{n-1})u+R_nK,\qquad
  U_n=\bigcup_{j=0}^nD_j\qquad (n\ge0).
\]
Each \(D_n\) contains \(R_{n-1}K\) about zero. For \(j\le n-2\),
\(D_j\) is strictly inside \(D_n\), since it lies in
\(2R_{n-2}K\). Consecutive disks overlap in their interiors but
neither contains the other: on the ray opposite to the new center
the predecessor reaches \(2R_{n-1}-R_{n-2}>R_{n-1}\) in units of
\(u\), whereas the new disk reaches only \(R_{n-1}\). The other
noncontainment follows from their areas.

Lemma~\ref{lem:twocross} applies to consecutive disks. Their two
crossings are the only directions in which the radial profiles
from the common interior point can coincide. Figure~\ref{fig:homothets}
distinguishes this interior point from the exterior homothety center.

\begin{figure}[ht]
\centering
\begin{tikzpicture}[scale=.51, every node/.style={font=\small}]
\draw[thick,blue!60!black] (3,0) circle (4);
\draw[thick,orange!85!black] (-.75,0) circle (1);
\draw[gray,dashed] (-2.4,0)--(2.2,0);
\draw[gray,dashed] (-2,0)--(-.875,.99216) (-2,0)--(-.875,-.99216);
\fill (-2,0) circle (2.5pt) node[left] {$h$};
\fill (0,0) circle (2.5pt) node[above right] {$o$};
\fill (-.875,.99216) circle (2.5pt) (-.875,-.99216) circle (2.5pt);
\node at (4.1,.35) {$D_n$};
\node at (-1.52,-1.34) {$D_{n-1}$};
\end{tikzpicture}
\caption{Two intersecting positive homothets in the disk example. The
dashed rays start at their exterior homothety center \(h\) and pass
through the crossings. Radial profiles for the tile construction
are taken instead from the common interior point \(o\).}
\label{fig:homothets}
\end{figure}
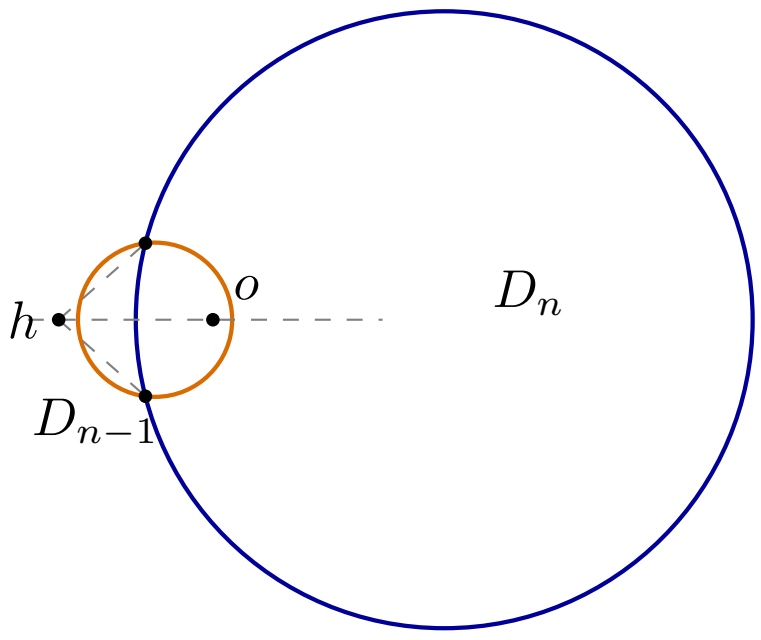

Take \(F_0=D_0\) and, for \(n\ge1\), define the closed tile by
\begin{equation}\label{eq:closed-tiles}
 F_n=\operatorname{cl}\bigl(D_n\setminus U_{n-1}\bigr).
\end{equation}
The closure includes the common seam and the two crossing points.
The interiors of the tiles are disjoint, and
\(U_n=U_{n-1}\cup F_n\) exhausts the plane as \(n\to\infty\).

To verify the topology, take radial functions from the common
interior point \(0\). Let \(r_n\) be the radial function of \(D_n\)
and \(r_*\) the maximum of the preceding radial functions. Both are
continuous. They agree only at the two directions of the crossings
with \(D_{n-1}\), since all the older disks lie strictly inside \(D_n\).
On one of the two complementary open arcs of directions \(r_n>r_*\);
on the other \(r_n<r_*\), by noncontainment in both directions.
Writing \(A\) for the positive arc, the closure in \eqref{eq:closed-tiles}
is exactly
\[
 \{\,r u : u\in\overline A,\quad r_*(u)\le r\le r_n(u)\,\}.
\]
The two radial graphs are simple arcs, disjoint except at the two
endpoints, and form a Jordan curve. The radial strip is the closed
Jordan disk it bounds: its strict radial inequalities give the
bounded open region between the arcs. Its boundary consists of
subarcs of the homothet boundaries. Indeed
\(U_{n-1}=D_{n-1}\cup D_{n-2}\) when \(n\ge2\), and any successive
pair crosses twice. This also proves rectifiability. The map
\(x\mapsto -Bx\) sends \(F_n\) to \(F_{n+1}\) for \(n\ge2\), so
for each \(B\) there are at most three similarity classes. In
particular the supremum for this construction is a maximum. Local
finiteness follows since \(F_n\) misses the interior of
\(R_{n-2}K\) for \(n\ge2\).

Discarding at most the summed areas of the earlier disks and
bounding the available perimeter by the sum of all the
homothet perimeters gives
\[
 |F_n|\ge |K|R_n^2\left(1-\frac{1}{B^2-1}\right),\qquad
 P_M(F_n)\le P_M(K)R_n\frac{B}{B-1}.
\]
Thus all diameters have a common positive lower bound by the area
bound, and one dilation imposes any \(d_0\). The supremum is at most
\[
 I_M(K)\,\frac{(B/(B-1))^2}{1-1/(B^2-1)}
     \longrightarrow I_M(K)\qquad (B\to\infty).
\]
Centrally symmetric strictly convex disks \(K\) approximate \(W\)
in Hausdorff distance: for instance take the unit balls of
\(\|\cdot\|_{W}+\delta\|\cdot\|_2\) as \(\delta\downarrow0\), where
\(\|\cdot\|_W\) is the gauge of \(W\). By continuity of area and mixed area,
\(P_M(K)\to P_M(W)=2|W|\), giving the desired upper bound.

Finally, attainment forces every Jordan tile to be homothetic
to \(W\). These convex tiles have a uniform fatness bound, and
their prescribed positive lower diameter bound implies local
finiteness by the contraction argument in
Appendix~\ref{app:window}. Theorem~\ref{thm:steinhaus-convex}
therefore gives \(A_6(W)=|W|\). An attained minimum enclosing six-gon can have
this area only if it equals \(W\). Central symmetry leaves a
parallelogram or a centrally symmetric hexagon, which tiles by
translations and attains \(4|W|\) after any required dilation.
\end{proof}

Each tile in the expanding construction is bounded, but the
family has no common upper diameter bound. This feature is essential
to the proof. Theorem~\ref{thm:jordan} therefore determines the
Euclidean value in the diameter-lower-bound setting of
\cite[Problem~C15]{CFG} for bounded rectifiable Jordan tiles, but
does not determine the sharp infimum among periodic tilings. After
the polygonal approximation, we give a separate periodic construction
with only two tile orbits.

\begin{corollary}[Approximation by polygonal tilings]\label{cor:polygonal}
The infimum in Theorem~\ref{thm:jordan} is unchanged if all tiles
are required to be simple polygons. The approximating tilings can
be chosen locally finite, with at most three similarity classes
in each tiling.
\end{corollary}
\begin{proof}
Use the same construction with a centrally symmetric convex
polygon \(K\) and a point \(u\in\partial K\). In the homothety taking
\(D_{n-1}\) to \(D_n\), the center is
\(H_n=2(-1)^{n-1}R_{n-1}u\). In coordinates centered on \(D_{n-1}\)
and divided by \(R_{n-1}\), this is
\((-1)^{n-1}(1+1/B)u\).
Take \(B>3\) outside the finitely many values for which
\((1+1/B)u\) belongs to a side line of \(K\). Indeed, each side
line misses the origin and hence meets the line through \(u\)
and the origin in at most one point. By central symmetry and
homothety, \(H_n\) is then on no side line of either \(D_{n-1}\)
or \(D_n\), for every \(n\ge1\).

The two-crossing argument of Lemma~\ref{lem:twocross} still
applies. Its only use of strict convexity is to give a singleton
contact on each extreme ray of the intersection as viewed from
\(H_n\). Here each such contact is again a singleton: an edge of
the intersection lies on a side line of one of the two polygons,
and no such line passes through \(H_n\). We again use the
closed tiles in \eqref{eq:closed-tiles}, including the common seams.
The radial-strip argument gives a Jordan boundary, which consists
of polygonal subchains of at most three homothet boundaries.
Consequently each tile is a simple polygon. The same
bounds for the areas and perimeters, the same local finiteness
and the similarity \(F_{n+1}=-BF_n\) for \(n\ge2\) remain valid.
Finally take centrally symmetric polygons \(K\) converging to
\(W\) in the Hausdorff metric. For each such \(K\) we may take
\(B\) arbitrarily large outside the finite exceptional set.
Continuity of area and mixed perimeter gives the infimum
\(4|W|\). The lower bound is the one in Theorem~\ref{thm:jordan}.
\end{proof}

\subsection{A periodic polygonal counterexample without convexity}
\begin{figure}[ht]
\centering
\begin{tikzpicture}[scale=1.38,line join=round]
\def\d{0.707107}
\begin{scope}[xshift=-1.85cm]
\fill[blue!12] (-\d,0)--(0,\d)--(\d,0)--(0,-\d)--cycle;
\draw[gray] (-1.12,0)--(-\d,0) (\d,0)--(1.12,0)
 (0,-1.12)--(0,-\d) (0,\d)--(0,1.12);
\draw[thick] (-\d,0)--(0,\d)--(\d,0)--(0,-\d)--cycle;
\node at (0,-1.34) {four cut corners};
\end{scope}
\begin{scope}[xshift=1.85cm]
\fill[blue!12] (-\d,0)--(0,\d)--(\d,0)--(0,-\d)--cycle;
\draw[gray] (-1.12,0)--(-\d,0) (\d,0)--(1.12,0)
 (0,-1.12)--(0,-\d) (0,\d)--(0,1.12);
\foreach \angle in {0,90,180,270} {
 \begin{scope}[rotate=\angle]
 \fill[blue!28] plot[domain=0:1,samples=33,variable=\x]
 ({(\x+.28*\x*(1-\x))*\d},{(1-\x+.28*\x*(1-\x))*\d}) -- cycle;
 \draw[densely dashed,gray] (0,\d)--(\d,0);
 \draw[thick] plot[domain=0:1,samples=33,variable=\x]
 ({(\x+.28*\x*(1-\x))*\d},{(1-\x+.28*\x*(1-\x))*\d});
 \end{scope}
}
\node at (0,-1.34) {four polygonal caps};
\end{scope}
\end{tikzpicture}
\caption{At each square-grid vertex the old diamond gains four
small caps. Each adjacent truncated grid square loses one cap at
each of its corners. The dashed chords have length one.}
\label{fig:steinhaus}
\end{figure}
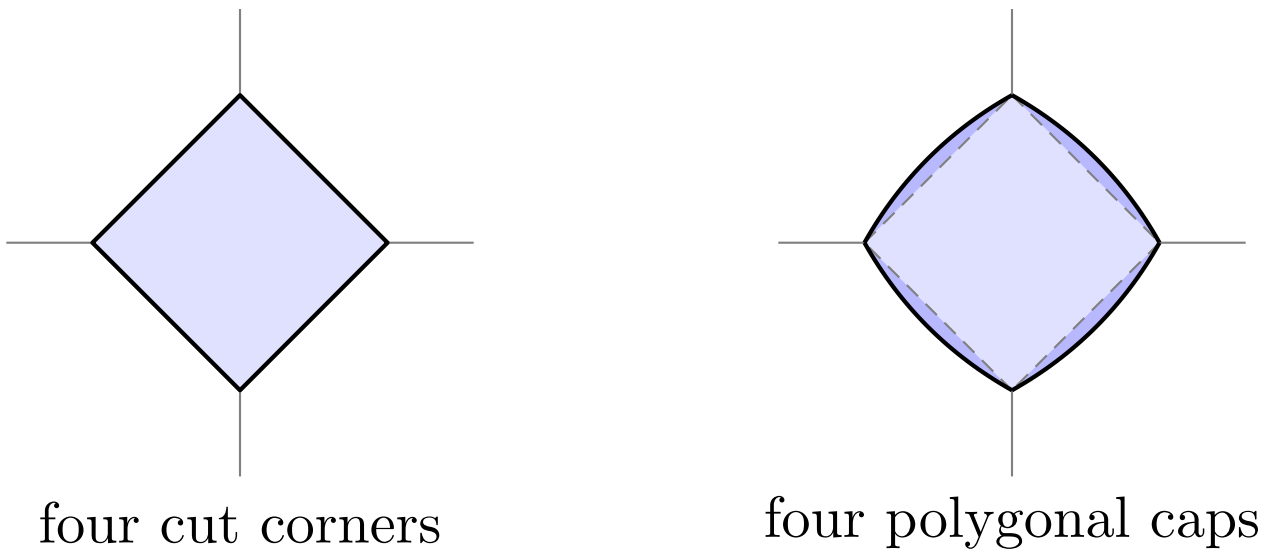

\begin{theorem}\label{thm:counter}
For every \(d_0>0\) there is a periodic Euclidean tiling by two
translation orbits of simple polygons of diameters at least \(d_0\)
such that every tile has isoperimetric ratio less than
\(13.84<8\sqrt3\).
\end{theorem}
\begin{proof}
Put \(d=1/\sqrt2\) and \(\ell=3/2\). Start with a square grid of
side \(\ell+2d\). Truncate each corner of each grid square along a
unit chord joining points at distance \(d\) from that corner. This
gives a diamond of side one at every grid vertex and a truncated
square in every grid face. At every chord, give the diamond a
small bulge into its larger neighbor. More precisely, in orthonormal
coordinates with that chord equal to \([0,1]\times\{0\}\) and the
positive normal pointing into the larger tile, use the graph of
the piecewise linear interpolant \(g_n\) of \(g(x)=4b x(1-x)\)
at \(x=j/n\), with \(b=7/100\) and \(n=32\). Transfer the region
between this graph and the chord from the larger tile to the diamond.

For instance, in the northeast quadrant about a grid vertex the
global coordinates of a cap point are
\(((x+y)/\sqrt2,(1-x+y)/\sqrt2)\), where \(0\le y\le g_n(x)\).
Since \(0\le g_n(x)\le 4b\min(x,1-x)\le\min(x,1-x)\), the cap
lies in the corner box \([0,d]^2\). The four such boxes in any grid
face have disjoint closures; at any grid vertex adjacent caps meet
only at a chord endpoint. Thus the modified boundaries are simple
polygonal curves and the transfer preserves the tiling. The two
tile types are translates within their respective orbits.
The tile at a grid vertex retains its original diamond, and the
larger tile retains its four straight sides of length \(\ell\).
Thus the diameters are at least \(\min(\sqrt2,\ell)\); dilation
handles any \(d_0\). The larger tile is not convex: the endpoints
of each original chord remain on it, but the relative interior
of the chord does not.

The area added at any chord is the composite trapezoidal sum
\[
   s=\int_0^1g_n(x)\,dx=\frac{2b}{3}\left(1-\frac1{n^2}\right)
                        =0.04662109375.
\]
The length \(a_n\) of the interpolant is at most the parabolic
arc length, and \(\sqrt{1+z}\le1+z/2\) for \(z\ge0\), so
\[
 a_n\le \int_0^1\sqrt{1+g'(x)^2}\,dx
       \le 1+\frac{8b^2}{3}=\frac{3799}{3750}=:a.
\]
The starting diamond has area \(1\), and the starting truncated
square has area \((\ell+2d)^2-2d^2=\ell^2+2\sqrt2\,\ell+1\).
The modified ratios are consequently bounded by
\[
 \frac{16a^2}{1+4s}<\frac{346}{25},
 \qquad
 \frac{16(\ell+a)^2}{\ell^2+2\sqrt2\,\ell+1-4s}
       <\frac{346}{25}.
\]
For the second comparison one can replace \(\sqrt2\) by \(707/500\)
and cross-multiply positive rational numbers. The first is rational
as written. Finally \((346/25)^2<192=(8\sqrt3)^2\).
Figure~\ref{fig:steinhaus} illustrates the cap transfer; neither the
diagram nor floating-point computations are needed for the proof.
\end{proof}

One translation orbit cannot give a counterexample: a tiling by
translations of one polygon has equal-area tiles. Scaling the area
to one and applying Hales's theorem \cite{Hales} gives a common
ratio at least \(8\sqrt3\). Thus the number of orbits in this
periodic construction is minimal.

The convex and nonconvex conclusions concern minimax ratios with
unequal areas. The counterexample does not bear on the unit-area
honeycomb theorem.

\appendix
\section{A disk-window mean bound with a lower diameter bound}\label{app:window}
For comparison with the minimax theorem, we retain the disk-window
argument of Davis \cite{Davis}. It uses a lower diameter bound but
does not require any upper bound. Its consequence is a lower bound
on a \emph{limsup} of window means, not a bound on the \emph{liminf}
as in \cite[Theorem~5.1]{LW}.
\begin{lemma}\label{lem:fatwindows}
Let \(\mathcal S\) tile the plane by compact convex tiles with
nonempty interiors. Suppose that \(d(F)=\operatorname{diam}F\ge d_0>0\)
and \(|F|\ge a d(F)^2\) for some \(a>0\) and every \(F\).
Then all tiles are polygons. Along some sequence \(r_j\to\infty\),
the mean number of graph edges of the tiles wholly inside \(r_jD\)
is at most \(6+o(1)\). On that sequence at least a fraction
\(1/4-o(1)\) of the contained tiles have at most six graph edges.
\end{lemma}
\begin{proof}
For a tile meeting a compact set, contract it about a point in the
intersection to diameter \(d_0\). The contracted copy lies in the
tile and in the \(d_0\)-neighborhood of the compact set, and has
area at least \(ad_0^2\). The disjoint interiors prove local finiteness.
Every boundary point of a tile belongs to another tile (approach it
from the exterior and use local finiteness); their intersection lies
in a line, by convexity and separation. This proves polygonality.

Join two tiles by an edge in the dual graph if their intersection is
a segment of positive length. The graph is simple and planar:
draw each contact through an interior point of its contact segment
to the two tile centers, chosen in the interiors. Distinct such
segments from a center meet only there by convexity. At an interior
point of a contact segment the two tiles occupy opposite half-disks,
so a graph edge of the tiling (subdividing sides at actual junctions)
corresponds to one distinct neighbor. For a finite set \(S\) of
tiles with outside neighbor set \(\partial S\) the planar edge bound gives
\[
 \sum_{F\in S}k(F)
 = e(S)+e(S\cup\partial S)-e(\partial S)
 \le 6|S|+3|\partial S|,
\]
where \(e(U)\) counts induced dual edges and \(k(F)\) counts graph
edges of \(F\).

Write \(N(R)=\#\{F:F\subset RD\}\). Then \(N(R)\to\infty\) and
\(N(R)\le\pi R^2/(ad_0^2)\). Thus there are arbitrarily large
\(R=3^j\) with \(N(3R)\le10N(R)\), since otherwise the growth along
that sequence eventually exceeds a factor of ten per step.
Let \(\mathcal A_R\) be the tiles meeting the annulus \(R\le |x|\le2R\).
For \(F\in\mathcal A_R\) put \(w_F=\min(1,d(F)/R)\). Contract \(F\)
about a point of the annulus by this construction: leave it unchanged
if \(d(F)\le R\), and otherwise contract it to diameter \(R\).
The resulting tiles lie inside \(3RD\), have disjoint interiors and
have area at least \(aR^2w_F^2\). Therefore
\[
 \sum_{\mathcal A_R}w_F^2\le9\pi/a=:K.
\]
At most \(K\) of these tiles have diameter greater than \(R\);
the others lie wholly in \(3RD\). If \(b(r)\) is the number of
tiles meeting the circle of radius \(r\), then the radii of a given
tile range over an interval of length at most its diameter. Hence
\[
 \frac1R\int_R^{2R} b(r)\,dr\le\sum_{\mathcal A_R}w_F
                         \le\sqrt{K\big(N(3R)+K\big)}.
\]
For the chosen large \(R\), there is an \(r\in[R,2R]\) with
\(b(r)\le\sqrt{K(10N(R)+K)}\). An outside neighbor of a tile contained
in \(rD\) meets its boundary circle. Since \(N(r)\ge N(R)\to\infty\),
we obtain \(|\partial S|/|S|\to0\) along the resulting radii. The
first conclusion follows from the planar edge bound. If a fraction
\(p\) of the tiles have no more than six edges, the mean is at least
\(3p+7(1-p)\); this gives the claimed fraction.
\end{proof}

\begin{corollary}
If the tile diameters are bounded below and the ratios \(I_M(F)\)
are uniformly bounded, the limsup of the arithmetic means of
\(I_M(F)\) over the tiles wholly contained in Euclidean disks
of radius \(R\) is at least \(4A_6(W)\).
\end{corollary}
\begin{proof}
Uniform boundedness of the ratios gives uniform fatness as in
Theorem~\ref{thm:steinhaus-convex}. Apply
Lemma~\ref{lem:fatwindows}. By \eqref{eq:cell} at arbitrary area,
\(I_M(F)\ge4A_{k(F)}(W)\). A supporting affine minorant to the
decreasing discretely convex sequence \(4A_k(W)\) at \(k=6\)
has nonpositive slope. Along the radii of the lemma its mean
is at least \(4A_6(W)-o(1)\).
\end{proof}


\begin{thebibliography}{99}
\raggedright
\bibitem{CFG} H.~T.~Croft, K.~J.~Falconer, and R.~K.~Guy,
\emph{Unsolved Problems in Geometry}, Springer, 1991, Problem C15, p.~96.
\bibitem{Davis} C.~Davis, \emph{L\'angi--Wang's disk-average question
for convex tilings}, online manuscript, November 2026,
\href{https://itsdavis.com/solved-conjectures/results/langi-wang-convex-tiling/proof/}
{proof and attribution}; see also the
\href{https://github.com/1337isnot1337/solved-conjectures/commit/6be048195c8960380060d5697ed8154173a2cedf}
{archived proof commit}.
\bibitem{FTcorr} L.~Fejes T\'oth, \emph{Isoperimetric problems for tilings,
corrigendum}, Mathematika \textbf{33} (1986), 189--191,
\href{https://doi.org/10.1112/S0025579300011177}{doi:10.1112/S0025579300011177}.
\bibitem{FMP} A.~Figalli, F.~Maggi, and A.~Pratelli,
\emph{A mass transportation approach to quantitative isoperimetric
inequalities}, Invent. Math. \textbf{182} (2010), 167--211.
\bibitem{Chakerian} G.~D.~Chakerian, \emph{The isoperimetric problem
in the Minkowski plane}, Amer. Math. Monthly \textbf{67} (1960),
1002--1004. \href{https://doi.org/10.2307/2309233}{doi:10.2307/2309233}.
\bibitem{Dowker} C.~H.~Dowker, \emph{On minimum circumscribed polygons},
Bull. Amer. Math. Soc. \textbf{50} (1944), 120--122.
\bibitem{Hales} T.~C.~Hales, \emph{The honeycomb conjecture},
Discrete Comput. Geom. \textbf{25} (2001), 1--22.
\href{https://doi.org/10.1007/s004540010071}{doi:10.1007/s004540010071}.
\bibitem{LW} Z.~L\'angi and S.~Wang, \emph{The honeycomb conjecture
in normed planes and an alpha-convex variant of a theorem of Dowker},
Int. Math. Res. Not. IMRN \textbf{2026} (2026), no.~1, rnaf372.
\href{https://doi.org/10.1093/imrn/rnaf372}{doi:10.1093/imrn/rnaf372}.
\bibitem{Niven} I.~Niven, \emph{Convex polygons that cannot tile the plane},
Amer. Math. Monthly \textbf{85} (1978), 785--792.

\end{thebibliography}
\end{document}